\documentclass[parskip = half]{scrartcl}

\usepackage[T1]{fontenc}
\usepackage{lmodern}
\usepackage{amsmath,amsthm,amssymb}
\usepackage{mathtools}
\mathtoolsset{showonlyrefs}
\usepackage[english]{babel}
\usepackage{csquotes}

\usepackage[backend=biber,
  style=alphabetic,
  sortcites=true,
  abbreviate=true,
  giveninits=true,
  maxbibnames=4,
  isbn=false,
  url=false,
  eprint=false]{biblatex}

\usepackage{xpatch}

\makeatletter
\patchcmd\blx@bblinput{\blx@blxinit}
                      {\blx@blxinit
                      }{}{\fail}
\makeatother
			     
\usepackage{dsfont}

\usepackage{xcolor}
\usepackage[colorlinks=true,allcolors={cyan!60!black}]{hyperref}
\usepackage{zref-clever}
\zcsetup{cap, nameinlink=true, abbrev=false}
\zcLanguageSetup{english}{type=assumption,
  Name-sg=Assumption, name-sg=assumption,
  Name-pl=Assumptions, name-pl=assumptions}

\newtheorem{theorem}{Theorem}[section]
\newtheorem{lemma}[theorem]{Lemma}
\newtheorem{corollary}[theorem]{Corollary}
\newtheorem{proposition}[theorem]{Proposition}

\theoremstyle{definition}
\newtheorem{definition}[theorem]{Definition}
\newtheorem{remark}[theorem]{Remark}

\AddToHook{env/lemma/begin}{\zcsetup{countertype={theorem=lemma}}}
\AddToHook{env/corollary/begin}{\zcsetup{countertype={theorem=corollary}}}
\AddToHook{env/proposition/begin}{\zcsetup{countertype={theorem=proposition}}}
\AddToHook{env/definition/begin}{\zcsetup{countertype={theorem=definition}}}
\AddToHook{env/remark/begin}{\zcsetup{countertype={theorem=remark}}}

\newcommand{\R}{\mathbb{R}}
\newcommand{\C}{\mathcal{C}}
\newcommand{\cH}{\mathcal{H}}
\newcommand{\eps}{\varepsilon}
\newcommand{\tr}{\mathrm{Tr}_n}
\newcommand{\dt}{\partial_t}
\newcommand{\rhou}{\rho_u}
\newcommand{\uopt}{u^\star}
\newcommand{\rhoini}{\bar{\rho}}
\newcommand{\Gm}{\Gamma^{-}}
\newcommand{\Gp}{\Gamma^{+}}
\newcommand{\sol}{\mathcal{S}}
\newcommand{\uad}{\mathcal{U}_{\mathrm{ad}}}

\newcommand{\intom}{\int_\Omega}
\newcommand{\dint}{\int_{\Q}}

\newcommand{\restrict}{\,\llcorner\,}
\newcommand{\N}{\mathbb{N}}
\DeclarePairedDelimiter{\abs}{\lvert}{\rvert}
\DeclarePairedDelimiter{\norm}{\lVert}{\rVert}

\newcommand{\Le}{\mathrm{L}}
\newcommand{\W}{\mathrm{W}}
\newcommand{\BV}{\mathrm{BV}}

\newcommand{\sT}{\mathsf{T}}

\newcommand{\dd}{\,\mathrm{d}}

\DeclareMathOperator{\dive}{div}
\DeclareMathOperator{\ddive}{Div}
\DeclareMathOperator{\proj}{proj}

\newcommand{\Q}{Q}
\newcommand{\bQ}{\partial\Q}
\newcommand{\Lews}[1]{\Le^{\infty}_{w^\ast}(#1)}

\begin{document}

\title{Optimal boundary control of continuity equations with BV drift fields}

\author{Christian Lange\thanks{FAU Erlangen-Nürnberg, Chair for Dynamics,
    Control, Machine Learning and Numerics (AvH Professorship).
    \href{mailto:christian.l.lange@fau.de}{christian.l.lange@fau.de}}
  \and Hannes Meinlschmidt\thanks{FAU Erlangen-Nürnberg, Chair for Dynamics,
    Control, Machine Learning and Numerics (AvH Professorship), and TU
    Clausthal, Institut für Mathematik.\newline
    \href{mailto:meinlschmidt@math.fau.de}{meinlschmidt@math.fau.de},
    \href{mailto:hannes.meinlschmidt@tu-clausthal.de}{hannes.meinlschmidt@tu-clausthal.de}}}
\date{}
\maketitle

\begin{abstract}
  \noindent We consider an optimal control problem for a linear continuity equation on a bounded domain, where the control acts as a Dirichlet boundary datum on the inflow part of the lateral boundary.
  The drift field is assumed to be of bounded variation in space with bounded divergence, so the classical method of characteristics is not available and the solutions do not admit traces on the boundary in the classical sense, which makes it necessary to use the framework of renormalized solutions.
  Based on interior and lateral trace renormalization and a renormalization in time, we prove a trace product rule and a duality formula between solutions to the continuity equation and its adjoint on bounded domains, which to our knowledge was previously only available on the whole space.
  The duality formula is interesting in itself, but also facilitates a characterization of optimal controls via adjoint calculus.
  The renormalization property moreover yields an energy identity by which the solution theory extends to square-integrable data.
  In this setting, the optimal control problem becomes a linear-quadratic problem in a weighted $\Le^2$ space on the inflow boundary, and we prove existence and uniqueness of an optimal control as well as a first-order optimality characterization by a projection formula.
\end{abstract}

\section{Introduction}

Consider a continuity equation of the form
\begin{equation}
  \left.\begin{aligned}
    \partial_t \rho + \dive(b \rho)  & = c\rho + f \qquad && \text{in}~ (0,\sT) \times \Omega, \\
    \rho(0) &= \bar \rho  && \text{in }\Omega, \\
    \rho &= u && \text{on}~\Gm
  \end{aligned} \qquad \right\}\tag{CE}\label{eq:main-equation}
\end{equation}
where the Dirichlet boundary datum $u$ is a control parameter acting on $\Gm \subseteq (0,\sT) \times \partial\Omega$, and, with $\Q \coloneq (0,\sT) \times \Omega$, an associated optimal control problem
\begin{equation}\label{eq:oc-problem} \left.\begin{aligned}
  \min_{\rho,u} \quad &\frac{\gamma}{2} \int_{\Q} \abs[\big]{\rho- \rho_d}^2 \dd x \dd t + \frac{\gamma_\sT}2\intom \abs[\big]{\rho(\sT)-\rho_{d, \sT}}^2 \dd x + \frac{\lambda}{2} \int _{\Gm} \abs{u}^2 \, \abs{\tr(b)} \dd \sigma\\[0.5em]
  \text{s.t.} \quad & \rho~\text{is the solution to~\eqref{eq:main-equation} with input $u$, and}~u_a \leq u \leq u_b~\text{on}~\Gm.
\end{aligned}\,\right\}\tag{OCP}
\end{equation}
In~\eqref{eq:main-equation}, $\Omega \subset \R^d$ is a bounded open set with a Lipschitz boundary, $b \colon \Q \to \R^d$ and $c \colon \Q \to \R$ are given bounded functions, and $\bar\rho \colon \Omega \to \R$ and $f \colon \Q \to \R$ are a given initial value and source term.
We will eventually assume that the drift field $b(t,\cdot)$ is of bounded variation on $\Omega$ with bounded divergence.
This allows for discontinuous drift fields, for which the classical method of characteristics is not available, and requires a well-posedness theory for bounded distributional solutions of the continuity equation that does not rely on it.

In this setting, it is \emph{a priori} not clear how to prescribe the Dirichlet boundary data $\rho = u$, and thus the control, on (parts of) the lateral boundary, since there is no well-defined trace operator for $\rho$ due to the lack of Sobolev regularity.
As usual for transport-type equations, it is only reasonable to prescribe Dirichlet input or control data for~\eqref{eq:main-equation} at the inflow region $\Gm = \{(t,x) \in (0,\sT) \times \partial\Omega \colon \tr(b)(t,x) < 0\}$ of $b$, where $\tr(b)$ is the normal trace of $b$ along the lateral boundary, so $\tr(b) = b \cdot n$ with the unit outer normal $n$ for smooth $b$.
For a distributional solution $\rho$ to~\eqref{eq:main-equation} with bounded right-hand side, the normal trace $\tr(\rho b)$ is well defined as well, and one can enforce the Dirichlet boundary datum $\rho = u$ by requiring that $\tr(\rho b) = u \tr(b)$ on $\Gm$.
These general principles and the associated well-posedness for~\eqref{eq:main-equation} are established in~\cite{CrippaUniqueness} using renormalized solutions.

The optimal control problem~\eqref{eq:oc-problem} aims to find an optimal input control $u \colon \Gm \to \R$ subject to box constraints $u_a \leq u \leq u_b$ such that the associated solution to the continuity equation optimally matches a given trajectory $\rho_d \colon \Q \to \R$ and/or a profile $\rho_{d,\sT}$ at final time $\sT$, weighted by the parameters $\gamma,\gamma_{\sT} \geq 0$ with $\gamma + \gamma_{\sT} > 0$.
There is also a Tikhonov regularizer for $u$ weighted by $\lambda$ and by $\abs{\tr(b)}$, which is the natural weight for boundary data on $\Gm$, and we use $\dd \sigma = \dd t \otimes \dd \cH^{d-1}$ as the measure on $\Gm$.

Drift fields of bounded variation that are not Lipschitz continuous are not only of mathematical interest but arise, for instance, as Darcy velocities in layered porous media, which are discontinuous across the interfaces between the layers.
In this context,~\eqref{eq:oc-problem} is related to the identification of inflow data from observations of the solution, see for instance~\cite{NeupauerWilson1999}.

\emph{Contribution}: Abstractly,~\eqref{eq:oc-problem} is a linear-quadratic optimal control problem subject to a linear state equation, a class of problems that is very well understood, and the analytical difficulties arise from the state equation.
In particular, we would like to characterize optimal solutions to~\eqref{eq:oc-problem} via adjoint calculus to obtain a projection formula and a representation of the gradient of the reduced objective function.
This requires an integration-by-parts or \emph{duality formula} between a solution $\rho$ to~\eqref{eq:main-equation} and a solution $q$ to the adjoint system to~\eqref{eq:main-equation}, the backward problem
\begin{equation*}
\begin{aligned}
    \partial_t q + \dive\bigl(b q\bigr)  & = \dive (b) q - cq + h \quad && \text{in}~ (0,\sT) \times \Omega,\\
    q(\sT) &= \bar q  && \text{in}~\Omega, \\
    q &= g && \text{on}~\Gp.
  \end{aligned}\end{equation*}
Due to the setup for the Dirichlet boundary data in~\eqref{eq:main-equation} and the equation above as described before, such a duality formula is nontrivial to achieve, since, essentially, it is \emph{a priori} not clear how $\tr(\rho b), \tr(q b)$ and $\tr(q\rho b)$ are related.
This observation was the starting point and motivation for our considerations.

The key tool to resolve this is the renormalization property of distributional solutions, which goes back to~\cite{DL89} for Sobolev drift fields and was extended to drift fields of bounded variation in~\cite{Ambrosio2004}.
Roughly speaking, it says that if $\rho$ is a bounded distributional solution to the continuity equation, then so is $\beta(\rho)$ for every $\beta \in \C^1(\R)$, with the right-hand side given by the chain rule as if $\rho$ were smooth.
Its counterpart on the lateral boundary is the \enquote{trace renormalization} from~\cite[Proposition~4.4]{Crippa2024}, which goes back to~\cite[Theorem~4.2]{ACM} and can be seen as a chain rule for traces, see also~\cite{CrippaUniqueness}. We complement both by a renormalization in time (\zcref{prop:renormalization-in-time}).

Using these renormalization properties with $\beta(s) = s^2$ and a polarization argument, we derive a product rule for traces (\zcref{thm:trace-product-rule-time-d}).
This leads to the duality formula
\begin{equation*}
  \dint (f q + h \rho) \dd x \dd t = \intom \rho(\sT) \bar q \dd x - \intom \bar \rho q(0) \dd x + \int_{\Gm} \tr(qb) u \dd \sigma + \int_{\Gp} \tr(\rho b) g \dd \sigma
\end{equation*}
for bounded data (\zcref{thm:duality-formula}).
To the best of our knowledge, for continuity equations with a non-Lipschitz drift, such duality formulas were previously available only on the whole space, see~\cite[Theorem~II.6]{DL89}.

Thus, despite the low regularity of the drift field and the lack of traces, the adjoint calculus for~\eqref{eq:oc-problem} is available, and~\eqref{eq:oc-problem} could already be treated with bounded data and controls, at least for bounded control constraints.
Moreover, the same renormalization properties even give an energy identity for~\eqref{eq:main-equation} (\zcref{lem:energy-identity}), by which the solution operator and the duality formula extend to square-integrable data with controls in the weighted space $\Le^2_b(\Gm) = \Le^2(\Gm;\abs{\tr(b)}\dd\sigma)$ (\zcref{thm:l2-extension,cor:l2-duality}).
This makes~\eqref{eq:oc-problem} a standard linear-quadratic optimal control problem in the Hilbert space $\Le^2_b(\Gm)$, which is more convenient and also covers the case without control constraints.
It has a unique optimal control, which is characterized by a projection formula involving the boundary values of the adjoint state on $\Gm$ (\zcref{thm:existence-boundary-control,thm:first-order}), and the problem is the closure of its restriction to bounded controls (\zcref{prop:bounded-approximation}).

\emph{Context}: We are not aware of results in the literature on optimal boundary control of continuity equations with non-Lipschitz drift fields in the multidimensional case.
Optimal control of one-dimensional, possibly nonlinear, hyperbolic balance laws, including boundary control, is considered for instance in~\cite{Ulbrich2002,PfaffUlbrich2015,SchmittUlbrich}.
The associated adjoint equations are backward transport equations with discontinuous coefficients, which are treated there via reversible solutions in the sense of~\cite{BouchutJames1998}, see also~\cite{BouchutJamesMancini2005} for the multidimensional case under a one-sided Lipschitz condition.
Control of the drift of a transport equation is considered in~\cite{JardeUlbrich2019}, motivated by optical flow problems, and for continuity equations on $\R^d$ with Lipschitz continuous drift fields in~\cite{Pogodaev2016,BonnetRossi2019}, see also~\cite{DuprezMoranceyRossi2019} for controllability.
Boundary controllability of stationary transport equations is studied in~\cite{BalJollivet2023}.

The majority of the works on renormalized solutions for continuity equations consider the whole space, see~\cite{DeLellis2008} for an overview, but there are also some approaches concerned with continuity equations on domains.
Among these,~\cite{Boyer2005} considers Sobolev drift fields, which was extended in~\cite{CrippaUniqueness} also to drift fields with $\BV$-regularity.
We essentially use latter framework.
We also mention the recent extension~\cite{Crippa2024}, which allows even vector fields that are only $\BV$ up to parts of the boundary, and~\cite{EtoGiga2025}, where inhomogeneous Dirichlet data in $\Le^p$ are treated for Sobolev drift fields on smooth domains.

\emph{Structure}: In \zcref{sec:distr-formulation} we recall the framework of~\cite{CrippaUniqueness,Crippa2024} for the continuity equation and the way of encoding the boundary values.
\zcref{sec:trace-renorm} collects the renormalization properties, including the renormalization in time and the trace product rule.
Next, in \zcref{sec:duality-formula} we derive the duality formula, and in \zcref{sec:l2} we extend the solution theory and the duality formula to square-integrable data.
Then in \zcref{sec:existence-of-oc} we prove existence and uniqueness of an optimal control to~\eqref{eq:oc-problem} and use the duality formula to prove a first-order optimality condition.
We conclude with some remarks on possible extensions in \zcref{sec:conclusion}.

\section*{Notation}
Fix a bounded open set $\Omega \subset \R^d$ with a Lipschitz boundary (Lipschitz graph sense,~\cite[Definition~1.2.1.1]{Grisvard2011}) and a number $\sT>0$.
Put $\Q \coloneq {(0,\sT) \times \Omega}$.
We use the following conventions and notations throughout the paper, mostly in alignment with~\cite{Crippa2024} for the reader's convenience, where $b\colon\Q \rightarrow\R^d$ will be a vector field and $\rho \colon \Q \rightarrow \R$:
\begin{itemize}
\item we set $\Lambda \coloneq (0, \sT) \times \partial \Omega$ and use the natural measure $\dd \sigma \coloneq \dd t \otimes \dd \mathcal{H}^{d - 1}$ on $\Lambda$, where $\mathcal{H}^{d-1}$ is the $(d-1)$-dimensional Hausdorff measure,
\item put $B = (1, b) \colon \Q \to \R \times \R^d$ and denote by $\Gm,\Gp\subseteq \Lambda$ the in- and outflow regions of $b$ (see \zcref{def:gamma}),
\item we denote by $\mathcal M(\Omega)$ the space of finite signed Radon measures on $\Omega$ (\cite[Definition~1.40]{AmbrosioFuscoPallara00}),
\item we denote by $n$ the unit outer normal to the lateral boundary $\partial\Omega$,
\item $\tr(G;\bQ)$ is the distributional normal trace of $G \colon \Q \to \R \times \R^d$ (see \zcref{def:distrib-norm-trace}),
\item $\tr(b)$ and $\tr(\rho b)$ as well as $\rho_0$ and $\rho_{\sT}$ are the restrictions of suitable space-time normal traces according to \zcref{def:normal-trace-by-restriction} and~\eqref{eq:defi-tr-b},
\item the lateral boundary value $\rho_{\Lambda} = \frac{{\tr(\rho b)}}{\tr(b)}\, \mathds{1}_{[\tr(b) \neq 0]}$ of $\rho$ on $\Lambda$ (and the same for $q$), see~\eqref{eq:defi-rho-lambda},
\item $\Le^p_b(\Gamma) \coloneq \Le^p(\Gamma; \abs{\tr(b)} \dd \sigma)$ for a measurable set $\Gamma \subseteq \Lambda$ and $1 \leq p \leq \infty$,
\item $\nabla$ and $\dive$ are the gradient and the (\emph{a priori} distributional) divergence with respect to the spatial variable,
\item if $v = (\alpha,b)$ with $\alpha \colon \Q\rightarrow\R$, then $\nabla_{t,x} v$ and $\ddive(v)$ are the full gradient and the (\emph{a priori} distributional) space-time divergence, that is, $\ddive (v)= \dt \alpha + \dive(b)$,
\item $\sol(b)$ is the set of distributional solutions to the continuity equation on $\Q$ with bounded right-hand sides (see \zcref{def:solution-set}),
\item $\Lews{\Omega}$ denotes $\Le^{\infty}(\Omega)$ with the weak-$\ast$ topology,
\item we use the convention that $\eta$ is a test function in $\C_c^\infty(\Q)$, while $\varphi$ is a global test function in $\C^\infty_c(\R \times \R^d)$.
\end{itemize}

\section{Distributional formulation of the continuity equation}\label{sec:distr-formulation} In this section we recall the framework established
in~\cite{CrippaUniqueness} and~\cite{Crippa2024} for solutions of the continuity equation
\begin{equation*}
  \left.\begin{aligned}
    \partial_t \rho + \dive(b \rho)  & = c\rho + f \qquad && \text{in}~ \Q, \\
    \rho(0) &= \bar \rho  && \text{in }\Omega, \\
    \rho &= u && \text{on}~\Gm
  \end{aligned} \qquad \right\}\tag{\ref{eq:main-equation}}\end{equation*}
where $b,c,\bar\rho,f$ and $u$ are given input data consisting of bounded functions.
As mentioned in the introduction, $\Gm$ will be the inflow region of $b$ that we rigorously define later in \zcref{def:gamma}.
A major challenge here is to set up a framework that allows us to incorporate the boundary data $\bar \rho$ and $u$ as in~\eqref{eq:main-equation} in a precise manner although the solution $\rho$ to~\eqref{eq:main-equation} will in general not admit sufficient regularity to yield a trace $\rho(t)\restrict \partial\Omega$.
Following~\cite{CrippaUniqueness} and~\cite{Crippa2024}, this can be done using distributional normal traces, which are defined for $\Le^p$-measure-divergence vector fields on bounded Lipschitz graph domains.
We introduce these traces next for the space-time cylinder $\Q$.
Since $\Omega$ is assumed to be a Lipschitz (graph) domain in $\R^d$, so is $\Q$ in $\R^{d+1} \simeq \R \times \R^d$.
We will use the distributional normal trace sometimes also for sets of the form $(s,t) \times \Omega \subseteq \Q$ without further mention.

\begin{definition}[$\Le^p$-measure-divergence vector fields]
  Let $1\leq p\leq \infty$.
  Given a vector field $G\colon \Q \rightarrow \R^{d+1}$, we say that $G\in \mathcal{MD}^p(\Q)$ if $G\in \Le^p(\Q;\R^{d+1})$ and $\ddive G \in \mathcal M(\Q)$.
\end{definition}

\begin{definition}[Distributional normal trace]\label{def:distrib-norm-trace}
  Let $G\in \mathcal{MD}^1(\Q)$ and put $\mu=\ddive G$.
  We define the \emph{distributional outward normal trace} $\tr (G;\partial \Q)$ by
  \begin{equation}\label{eq:distr_norm_trace}
    \bigl\langle \tr (G;\partial \Q), \varphi\bigr\rangle \coloneq \int_\Q\varphi \,\dd\mu + \int_\Q G\cdot \nabla_{t,x} \varphi\,\dd x \dd t\qquad (\varphi \in \C^\infty_c(\R \times \R^d)).
  \end{equation}
\end{definition}

If $G \in \mathcal{MD}^\infty(\Q)$, then $\tr (G;\partial \Q)$ is actually given by an $\Le^\infty$-function.
This is a crucial result for what follows. Here is the precise result:

\begin{proposition}[{\cite[Proposition~3.2]{ACM}}]\label{prop:ACM}
  Let $G\in \mathcal{MD}^\infty(\Q)$.
  Then the distribution defined in~\eqref{eq:distr_norm_trace} is given by an $\Le^\infty$-function on $\partial \Q$, which we still denote by $\tr (G;\partial \Q)$, and
  \begin{align*}
    \norm[\big]{\tr (G;\partial \Q)}_{\Le^\infty(\partial \Q)} \leq \norm{G}_{\Le^\infty(\Q;\R^{d+1})}.
  \end{align*}
\end{proposition}

We return to the continuity equation.
Let $c, f \in \Le^\infty(\Q)$ and $b \in \Le^\infty(\Q;\R^d)$ and consider $B \coloneq (1, b) \colon \Q \to \R \times \R^d$.
Then, formally, if $\rho \in \Le^\infty(\Q)$ is a solution to~\eqref{eq:main-equation} in the sense of distributions on $\Q$,
\begin{align*}
  \ddive(\rho B) = \dt \rho + \dive(b \rho) = c \rho + f \in \Le^\infty(\Q).
\end{align*}

This observation motivates the following definition:

\begin{definition}\label{def:solution-set} For $b \in \Le^\infty(\Q;\R^d)$, let $B = (1, b)$ and put
  \begin{equation*}
    \sol(b) \coloneq \Bigl\{ \rho \in \Le^{\infty}(\Q) \colon \ddive(\rho B) \in \Le^{\infty}(\Q)\Bigr\}.
  \end{equation*}
\end{definition}

So $\sol (b)$ is the set of bounded solutions to the continuity equation in the sense of distributions on $\Q$ with a bounded right-hand side.
It is a Banach space with its natural norm: 

\begin{proposition}\label{prop:properties-sol-b}
  Let $\norm{\rho}_{\sol(b)} \coloneq \norm{\rho}_{\Le^\infty(\Q)} + \norm{\ddive(\rho B)}_{\Le^\infty(\Q)}$.
Then $(\sol(b),\norm{\cdot}_{\sol(b)})$ is a Banach space.
\end{proposition}
\begin{proof}
  It is sufficient to prove that the (unbounded) linear operator $\ddive(\cdot B)\colon\Le^\infty(\Q) \rightarrow \Le^\infty(\Q)$ is closed with domain $\sol(b)$, since $\norm{\cdot}_{\sol(b)}$ is precisely its graph norm.
So let $ \rho_k \rightarrow \rho$ in $\Le^\infty(\Q)$ and $f_k \coloneq \ddive(\rho_k B) \rightarrow f$ in $\Le^\infty(\Q)$.
  We prove $f = \ddive(\rho B)$: for all $\eta \in \C_c^\infty(\Q)$, we have
  \begin{equation*}
    \dint f \eta \dd x \dd t= \lim_{k \rightarrow \infty} \dint f_k \eta \dd x \dd t = -\lim _{k \rightarrow \infty}  \dint  \rho_kB  \cdot \nabla_{t,x} \eta \dd x \dd t=   - \dint  \rho B \cdot \nabla_{t,x} \eta\dd x \dd t.\qedhere
  \end{equation*}
\end{proof}

For the next definitions we assume that $b \in \Le^{\infty}(\Q;\R^d)$ and $\rho \in \sol(b)$.
Recall that we put $\Lambda \coloneq (0, \sT) \times \partial \Omega$.
We would like to define a boundary normal trace in the sense of $n \cdot (\rho b\restrict \Lambda)$, yet the restriction of $\rho b$ to $\Lambda$ is not meaningful at this point.
However, by definition, $\rho \in \sol(b)$ in particular implies that $\rho B \in \mathcal{MD}^\infty(\Q)$.
By \zcref{prop:ACM}, there is a well-defined distributional normal trace $\tr (\rho B; \bQ) \in \Le^\infty(\bQ)$ with
\begin{equation}\label{eq:normal-trace-continuity-estimate}
  \norm{\tr(\rho B; \bQ)}_{\Le^\infty(\bQ)} \leq \norm{\rho B}_{\Le^{\infty}(\Q;\R^{d+1})} \leq \norm{\rho}_{\Le^\infty(\Q)} \bigl(\norm{b}_{\Le^\infty(\Q;\R^{d})} +1 \bigr).
\end{equation}
\begin{definition}[Normal traces]\label{def:normal-trace-by-restriction} Let $b \in \Le^{\infty}(\Q;\R^d)$ and $\rho \in \sol(b)$.
  Define
  \begin{equation*}
    \tr(\rho b) \coloneq \tr (\rho B; \bQ) \restrict \Lambda.
  \end{equation*}
  Moreover, put
  \begin{equation*}
    \rho_0 = - \tr (\rho B; \bQ) \restrict ({\{0\} \times \Omega}) \quad \text{and} \quad \rho_\sT = \tr (\rho B; \bQ) \restrict {(\{\sT\} \times \Omega)}.
  \end{equation*}
\end{definition}

Then we obtain from~\eqref{eq:normal-trace-continuity-estimate}, with the obvious identifications,
\begin{align}\label{eq:boundedness-trace}
  \max \bigl(\norm{\tr(\rho b)}_{\Le^\infty(\Lambda)}, \norm{\rho_0}_{\Le^\infty(\Omega)}, \norm{\rho_\sT}_{\Le^\infty(\Omega)}\bigr) \leq \norm{\rho}_{\Le^\infty(\Q)} \bigl(\norm{b}_{\Le^\infty(\Q;\R^d)}+1 \bigr).
\end{align}
The normal trace thus defined allows for a satisfying variational description of $\sol(b)$.
This follows quite directly from the definition, cf.\ also~\cite[Lemma~3.3]{CrippaUniqueness} or~\cite[Lemma~2.1]{CrippaExistence}.

\begin{lemma}\label{lem:Crippa-distr-lemma} Let $b \in \Le^{\infty}(\Q;\R^d)$ and $\rho \in \sol(b)$, and let $\mu \in \Le^\infty(\Lambda)$ and $\alpha,\omega \in \Le^\infty(\Omega)$ be given.
  Then we have
  \begin{multline*}
    \int_{\Lambda}  \mu  \varphi \, \dd \sigma + \int_{\Omega} \varphi(\sT,\cdot)\omega \dd x-      \int_\Omega \varphi(0,\cdot) \alpha \, \dd x \\ =    \dint  \rho \bigl( \partial_t \varphi + b \cdot \nabla \varphi \bigr) \dd x \dd t  +   \dint \ddive(\rho B) \varphi \dd x \dd t
  \end{multline*}
  for every $\varphi \in \C^{\infty}_c (\R \times \R^d)$ \emph{if and only if} $\tr(\rho b) = \mu$, $\rho_{\sT} = \omega$ and $\rho_0 = \alpha$ almost everywhere on $\Lambda$ and $\Omega$, respectively.
\end{lemma}

It is moreover of interest to understand how $\rho_0$ and $\rho_{\sT}$ are related to suitably interpreted $\rho(0)$ and $\rho(\sT)$. See \zcref{sec:trace-renorm} for that and more. In the rigorous distributional formulation for the continuity equation~\eqref{eq:main-equation} we will require that $\rho_0 = \bar \rho$, cf.~\zcref{def:distributional-solution}.
For this purpose, note that if $b \in \Le^{\infty} (\Q; \R^d)$ is such that $\dive(b) \in \mathcal{M}(\Q)$,  then $B \in \mathcal{MD}^\infty(\Q)$ and we obtain a normal trace for $b$ itself: \begin{align}\label{eq:defi-tr-b}
  \tr(b) \coloneq \tr(1 \cdot b) \coloneq \tr(B; \bQ) \restrict  {\Lambda}.
\end{align}
This also allows us to give precise definitions of the strict in- and outflow regions $\Gm$ and $\Gp$ associated with $b$:

\begin{definition}[In-/outflow region]\label{def:gamma}
  For $b \in \Le^{\infty} (\Q; \R^d)$ with $\dive(b) \in \mathcal{M}(\Q)$, let
  \begin{align*}
\Gamma^\pm = \Gamma^{\pm}(b) &\coloneq \Bigl \{(t, x) \in (0, \sT) \times \partial \Omega \colon \tr(b)(t, x)  \gtrless 0 \Bigr\}.
  \end{align*}
\end{definition}
For $\rho \in \sol(b)$, we moreover define the \emph{lateral boundary value}
\begin{equation}\label{eq:defi-rho-lambda}
  \rho_\Lambda \coloneq \frac{\tr(\rho b)}{\tr(b)}\, \mathds{1}_{[\tr(b) \neq 0]} \quad \text{on}~\Lambda.
\end{equation}
By definition, $\tr(\rho b) = \rho_\Lambda \tr(b)$ on $[\tr(b) \neq 0]$.
Under the assumptions of \zcref{thm:uniqueness-theorem,sec:trace-renorm}, this identity extends to all of $\Lambda$, and $\rho_\Lambda$ is bounded, see \zcref{rem:trace-b-zero-implies-trace-brho}.
We can now define distributional solutions to~\eqref{eq:main-equation} as functions $\rho \in \Le^{\infty}(\Q)$ that solve the continuity equation in the sense of distributions, with initial and boundary data prescribed via the normal traces from \zcref{def:normal-trace-by-restriction}.
These traces are well defined, since the equation implies $\rho \in \sol(b)$.

\begin{definition}[{Distributional solution to~\eqref{eq:main-equation}}]\label{def:distributional-solution}
  Let $b \in \Le^{\infty} (\Q; \R^d)$ with $\dive(b)\in \mathcal{M}(\Q)$.
  Additionally, let $u \in \Le^\infty(\Gm)$, $\bar \rho \in \Le^\infty(\Omega)$ and $c, f \in \Le^\infty(\Q)$ be given.
  Then we say that $\rho \in \Le^{\infty}(\Q)$ is a distributional solution to~\eqref{eq:main-equation} if $\ddive(\rho B) = c\rho + f$ in the sense of distributions on $\Q$ and
  \begin{equation*}
    \rho_0 = \bar \rho\quad\text{a.e.\ in}~\Omega, \qquad \tr(\rho b) = u \tr(b)\quad\text{a.e.\ on}~\Gm.
  \end{equation*}
\end{definition}

With \zcref{lem:Crippa-distr-lemma}, we obtain a variational description of the foregoing solution concept:

\begin{remark}\label{rem:actual-distr-formulation}
  In the setting of \zcref{def:distributional-solution}, $\rho \in \Le^{\infty}(\Q)$ is a distributional solution to~\eqref{eq:main-equation} \emph{if and only if} it satisfies, for every $\varphi \in \C^{\infty}_c (\R \times \R^d)$,
\begin{multline}\label{eq:actual-distr-formulation}
    \int_{\Gm}  u\tr (b)  \varphi \dd\sigma + \int_{\Lambda\setminus\Gm}  \tr(\rho b)  \varphi \dd \sigma + \int_{\Omega}\varphi(\sT,\cdot)\rho_{\sT} \dd x -      \int_\Omega \varphi(0,\cdot) \bar \rho \dd x \\ =    \dint  \rho \big( \partial_t \varphi + b \cdot
    \nabla \varphi \big) \dd x \dd t  +   \dint (c \rho + f) \varphi \dd x \dd t.
  \end{multline}
\end{remark}

We note that at this point it is neither clear nor true in general (cf.~\cite{CrippaUniqueness}) that $\tr(\rho b) = 0$ on $\Lambda \setminus (\Gp \cup \Gm) = [\tr(b) = 0]$.
It will be true under additional assumptions, see \zcref{rem:trace-b-zero-implies-trace-brho}, such as the following ones, which also imply existence and uniqueness of distributional solutions to~\eqref{eq:main-equation}.
This is a main result in~\cite{CrippaExistence} and~\cite[Theorem~1.1]{CrippaUniqueness}:
\begin{theorem}\label{thm:uniqueness-theorem}
  Let $b \in \Le^\infty(\Q; \R^d) \cap \Le^1(0,\sT; \BV(\Omega;\R^d))$ with $\dive(b) \in \Le^\infty(\Q)$ and let $u \in \Le^\infty(\Gm)$, $\bar \rho \in \Le^\infty(\Omega)$ and $c, f \in \Le^\infty(\Q)$ be given.
  Then there exists a unique distributional solution to~\eqref{eq:main-equation} in the sense of \zcref{def:distributional-solution}.
\end{theorem}

From~\cite[Lemma~3.4]{CrippaExistence} and a simple application of the closed graph theorem (or a direct calculation)
we also have the following \emph{a priori} estimates:

\begin{lemma}\label{lem:a-priori-estimates} In the situation of \zcref{thm:uniqueness-theorem}, the solution $\rho \in \sol(b)$ satisfies
  \begin{multline*}
    \norm{\rho}_{\Le^\infty(\Q)} \leq \bigl(\norm{u}_{\Le^\infty(\Gm)} + \norm{\bar \rho}_{\Le^\infty(\Omega)} + \norm{f}_{\Le^\infty(\Q)} \sT\bigr)\\  \cdot \exp \Bigl(\left( \norm{\dive(b)}_{\Le^\infty(\Q)} + \norm{c}_{\Le^\infty(\Q)} \right) \sT \Bigr).
  \end{multline*}
  In particular, the solution map for~\eqref{eq:main-equation} $(\bar{\rho},u,f) \mapsto \rho$ is a continuous linear operator $\Le^{\infty}(\Omega) \times \Le^{\infty}(\Gm) \times \Le^{\infty}(\Q) \to \sol(b)$.
\end{lemma}

\section{Continuity in time and trace renormalization}
\label{sec:trace-renorm}

We next clarify the relation between the condition $\rho_0 = \bar{\rho}$ in \zcref{def:distributional-solution} with an \enquote{initial value} understanding such as $\rho_0 = \rho(0)$.
Recall that $\Lews{\Omega}$ denotes $\Le^{\infty}(\Omega)$ with the weak-$\ast$ topology.
\begin{lemma}\label{lem:weak-continuity-and-trace}
  Let $b \in \Le^{\infty}(\Q;\R^d)$ and $\rho \in \sol(b)$.
  Then $\rho$ has a unique representative $\rho^{*}$ which is in $\C([0,\sT];\Lews{\Omega})$.
  In particular, $\rho^{*}(0) = \rho_0$ and $\rho^{*}(\sT) = \rho_{\sT}$ a.e.\ on $\Omega$, and for every $\tau \in (0,\sT)$, again a.e.\ on $\Omega$:
  \begin{align*}
    \rho^{*}(\tau)  = - \tr \bigl(\rho B; \partial((\tau,\sT)\times\Omega)\bigr) \restrict (\{\tau\} \times \Omega)=  \tr \bigl(\rho B; \partial((0,\tau)\times\Omega)\bigr) \restrict (\{\tau\} \times \Omega).
  \end{align*}
\end{lemma}

\begin{proof}
  The fact that $\rho$ has a weak-$\ast$ continuous representative $\rho^{*} \in \C([0, \sT]; \Lews{\Omega})$ is a folklore result for transport and continuity equations.
  The critical point is that
  \begin{equation*}
    \frac{\dd}{\dd t} \int_{\Omega} \rho \xi \dd x = \int_{\Omega} \bigl(\ddive(\rho B)\xi + \rho b \cdot \nabla \xi\bigr) \dd x \in \Le^{\infty}(0,\sT) \qquad (\xi \in \C_{c}^{\infty}(\Omega)).
  \end{equation*}
  We refer to~\cite[Remark~2.2.2]{crippa2009flow} for the construction.
  The representative must necessarily be unique, since two continuous representatives would have to agree almost everywhere and the gaps are filled uniquely from continuity.
  Let $s \in (0,\sT)$ and $\eps>0$ such that $s \in (\varepsilon, \sT - \eps)$, set
  \begin{align*}
    \bar{\zeta}_{\eps, s}(t)\coloneq \begin{cases} 1 & \text{if } 0 \leq t \leq        s - \eps, \\
      \frac{1}{2\eps}(s - t) + \frac{1}{2} &\text{if } s - \eps < t < s + \eps, \\
      0 &\text{if } s + \eps \le t,
    \end{cases}
  \end{align*}
  and define $\zeta_{\varepsilon,s}(t) = \bar{\zeta}_{\eps, s}(\abs{t})$.
  Now consider the normal trace definition~\eqref{eq:distr_norm_trace} for the weak-$\ast$ continuous version $\rho^{*}$ for the particular test function family $\varphi(t,x) \coloneq \zeta_{\eps, s}(t)\xi(x)$ with $\xi \in \C_c^{\infty}(\Omega)$.
  Although $\zeta_{\varepsilon,s}$ is only Lipschitz continuous, it is easy to see that~\eqref{eq:distr_norm_trace} in fact extends to hold for all $\varphi \in \C^{0,1}_c(\R \times \R^{d})$.
  Then~\eqref{eq:distr_norm_trace} becomes
  \begin{equation*}
    -\int_{\Omega} \rho_0 \xi \dd x = - \frac{1}{2\varepsilon} \int_{s-\varepsilon}^{s+\varepsilon}\int_{\Omega} \rho^{*}\xi \dd x \dd t + \int_{\Q} \zeta_{\varepsilon,s} \bigl(\ddive(\rho^{*} B)\xi + \rho^{*} b \cdot \nabla\xi\bigr) \dd x \dd t.
  \end{equation*}
  By choice of the representative, $t \mapsto \int_{\Omega} \rho^{*}(t)\xi \dd x$ is continuous.
  Thus, taking the limit $\varepsilon\downarrow 0$ with dominated convergence, we obtain
  \begin{equation*}
    -\int_{\Omega} \rho_0 \xi \dd x = -\int_{\Omega} \rho^{*}(s)\xi \dd x + \int_{\Q} \bigl(\ddive(\rho^{*} B)\xi + \rho^{*} b \cdot \nabla\xi\bigr) \mathds{1}_{(0,s)} \dd x \dd t.
  \end{equation*}
  Another application of dominated convergence for $s \downarrow 0$ gives
  \begin{equation*}
    -\int_{\Omega} \rho_0 \xi \dd x = -\lim_{s\downarrow 0}\int_{\Omega} \rho^{*}(s)\xi \dd x = - \int_{\Omega} \rho^{*}(0)\xi \dd x.
  \end{equation*}
  Since $\xi \in \C_c^{\infty}(\Omega)$ was arbitrary, this implies that $\rho^{*}(0) = \rho_0$ a.e.\ on $\Omega$.
  For $\rho^{*}(\sT) = \rho_{\sT}$, use $\varphi(t,x) \coloneq \zeta_{\varepsilon,s}(t-\sT)\xi(x)$ with $\xi \in \C_c^{\infty}(\Omega)$ as before.
  Then the proof is the same.
  For the claim about $\rho^*(\tau)$ for $\tau \in (0,\sT)$, repeat the proof with $(\tau,\sT)\times\Omega$ and $(0,\tau)\times\Omega$ in place of $\Q$; the assumptions are clearly still satisfied, and it remains to observe that the weak-$\ast$ continuous representatives of the restrictions of $\rho$ to either subinterval are still exactly $\rho^{*}$.
\end{proof}

In the situation of \zcref{lem:weak-continuity-and-trace}, we will, as usual, just say that $\rho \in \C([0,\sT]; \Lews{\Omega})$ and write $\rho(t)$ for every $t \in [0,\sT]$ with the understanding of identifying $\rho$ with the corresponding representative almost everywhere.
It will be necessary to work with the representative $\rho^*$ directly a few times below, though.
With $\rho \in \C([0,\sT]; \Lews{\Omega})$, point evaluations are continuous and contractive:

\begin{corollary}
  \label{cor:point-evaluation-continuous}
  Let $b \in \Le^{\infty}(\Q;\R^d)$ and $\rho \in \sol(b)$.
Then
  \begin{equation*}
    \norm{\rho(t)}_{\Le^{\infty}(\Omega)} \leq \norm{\rho}_{\Le^\infty(\Q)} \qquad (t \in [0,\sT]).
  \end{equation*}
  In particular, for every $t \in [0,\sT]$, the point evaluation $\delta_t \colon \rho \mapsto \rho(t)$ is a linear continuous operator $\sol(b) \to \Le^{\infty}(\Omega)$.
\end{corollary}

\begin{proof}
  We use $\rho \in \C([0,\sT]; \Lews{\Omega})$ by \zcref{lem:weak-continuity-and-trace}. The
  claimed bound is already true for all $t \in [0,\sT] \setminus N$ for a set $N$ with $\abs{N} = 0$.
  For $t \in N$, pick a sequence $(t_k) \subseteq [0,\sT] \setminus N$ such that $t_k \to t$.
  Then $\rho^{*}(t_k) \to \rho^{*}(t)$ in $\Lews{\Omega}$ and
  \begin{equation*}
    \norm{\rho^{*}(t)}_{\Le^{\infty}(\Omega)} \leq \liminf_{k\to\infty} \norm{\rho^{*}(t_k)}_{\Le^{\infty}(\Omega)} \leq \norm{\rho}_{\Le^{\infty}(\Q)}.
  \end{equation*}
  Continuity of the point evaluation is then clear.
\end{proof}

Next we are interested in renormalization properties for the distributional normal trace.
For these we switch to the regularity assumptions as in \zcref{thm:uniqueness-theorem}.
The first aspect is interior renormalization, going back to the seminal Ambrosio renormalization theorem~\cite[Theorem~3.5]{Ambrosio2004}. We mention that Ambrosio does not need the full assumptions that we impose.
\begin{proposition}[{\cite[Theorem~3.5]{Ambrosio2004}}]
  \label{prop:ambrosio}
  Let $b \in \Le^\infty(\Q; \R^d) \cap \Le^1(0,\sT; \BV(\Omega;\R^d))$ with $\dive(b) \in \Le^\infty(\Q)$.
  Suppose that $\rho\in\sol(b)$ and that $\beta \in \C^1(\R)$.
  Then $\beta(\rho) \in \sol(b)$ with
  \begin{equation}\label{eq:ambrosio-Div}
  \ddive(\beta(\rho)B) = \dive(b)\bigl[\beta(\rho) - \rho\beta'(\rho)\bigr] + \ddive(\rho B)\beta'(\rho).\end{equation}
\end{proposition}
Next, we recall the lateral trace renormalization from~\cite[Proposition~4.4]{Crippa2024}.
All traces in the statement are well defined by assumption and by \zcref{prop:ambrosio}.
\begin{theorem}[Trace renormalization] \label{thm:trace-renormalization} Let $b \in \Le^\infty(\Q; \R^d) \cap \Le^1(0,\sT; \BV(\Omega;\R^d))$ with $\dive(b) \in \Le^\infty(\Q)$ be given.
  Suppose that $\rho \in \sol(b)$ and $\beta \in \C^1(\R)$.
Then, almost everywhere on $\Lambda$,
  \begin{align}\label{eq:trace-renormalization}
    \tr(\beta(\rho)b) = \beta(\rho_\Lambda) \tr(b).
  \end{align}
\end{theorem}

\begin{remark}
  \label{rem:trace-b-zero-implies-trace-brho}
  \zcref{thm:trace-renormalization} with $\beta(s) = s$ implies that $\tr(\rho b) = \rho_\Lambda \tr(b)$ almost everywhere on $\Lambda$, in particular, $\tr(\rho b) = 0$ on $[\tr(b) = 0]$.
  Moreover, put $M \coloneq \norm{\rho}_{\Le^\infty(\Q)}$ and consider $\beta(s) = ((\abs{s} - M)_+)^2$.
  Then $\beta \in \C^1(\R)$ and we have $\beta(\rho) = 0$ almost everywhere on $\Q$.
  With~\eqref{eq:trace-renormalization} it follows that $\beta(\rho_\Lambda) \tr(b) = 0$, so $\abs{\rho_\Lambda} \leq M$ almost everywhere on $[\tr(b) \neq 0]$.
  Since $\rho_\Lambda = 0$ elsewhere, we find $\norm{\rho_\Lambda}_{\Le^\infty(\Lambda)} \leq \norm{\rho}_{\Le^\infty(\Q)}$.
\end{remark}
We complement the lateral trace renormalization by a trace renormalization in time.
Again we build upon \zcref{prop:ambrosio}.

\begin{proposition}[Renormalization in time]\label{prop:renormalization-in-time}
  Let $b \in \Le^\infty(\Q; \R^d) \cap \Le^1(0,\sT; \BV(\Omega;\R^d))$ with $\dive(b) \in \Le^\infty(\Q)$.
  Let $\rho \in \sol(b)$ with the $\Lews{\Omega}$-continuous representative $\rho^{*}$.
  Let further $\beta \in \C^1(\R)$ and denote by $\beta(\rho)^{*}$ the $\Lews{\Omega}$-continuous representative of $\beta(\rho) \in \sol(b)$.
  Then $\beta(\rho^{*}(t)) = \beta(\rho)^{*}(t)$ for all $t \in [0,\sT]$.
\end{proposition}
\begin{proof}
Let first $\tau \in (0,\sT)$ be fixed.
  We define an auxiliary function $\varrho$ derived from $\rho$ by setting $\varrho(t) = \rho^{*}(\tau)$ for $t \in [0,\tau]$ and $\varrho(t) = \rho^{*}(t)$ otherwise.
Then $\varrho \in \sol(\mathds{1}_{(\tau,\sT)}b)$.
  Indeed, $\ddive(\rho B) \in \Le^{\infty}((\tau,\sT)\times\Omega)$, so with \zcref{lem:weak-continuity-and-trace} and~\eqref{eq:distr_norm_trace} we have for every $\eta \in \C_c^{\infty}(\Q)$,
  \begin{equation*}
    - \int_{\tau}^{\sT} \int_{\Omega} \rho B \cdot \nabla_{t,x} \eta  \dd x \dd t =  \int_{\Omega} \rho^{*}(\tau) \eta(\tau,\cdot) \dd x + \int_{\tau}^\sT\int_{\Omega} \ddive(\rho B)\eta \dd x \dd t.
  \end{equation*}
  With $B_{\tau} \coloneq (1,\mathds{1}_{(\tau,\sT)}b)$ and Fubini it follows that
  \begin{align*}
    \bigl\langle \ddive(\varrho B_{\tau}),\eta \bigr\rangle & = - \int_0^{\tau} \int_{\Omega}\rho B \cdot \nabla_{t,x} \eta  \dd x \dd t- \int_{\tau}^{\sT} \int_{\Omega} \rho B \cdot \nabla_{t,x} \eta  \dd x \dd t \\ & = - \int_0^{\tau} \int_{\Omega} \rho^{*}(\tau) \partial_t\eta \dd x \dd t - \int_{\tau}^{\sT} \int_{\Omega} \rho B \cdot \nabla_{t,x} \eta  \dd x \dd t \\ & =  \int_{\tau}^\sT\int_{\Omega} \ddive(\rho B)\eta \dd x \dd t.
  \end{align*}
  So $\varrho \in \sol(\mathds{1}_{(\tau,\sT)}b)$.
  Again with \zcref{prop:ambrosio}, $\beta(\varrho) \in \sol(\mathds{1}_{(\tau,\sT)}b)$, too.
  Thus $\beta(\varrho)$ has a unique weak-$\ast$ continuous representative $\beta(\varrho)^{*}$.
  Since $\beta(\varrho) \equiv \beta(\rho^{*}(\tau))$ is constant on $[0,\tau]$, we have $\beta(\varrho)^{*}(t) = \beta(\rho^{*}(\tau))$ for all $t \in [0,\tau]$.
  On the other hand, for almost all $t \in (\tau,\sT)$, we know that $\beta(\varrho(t)) = \beta(\rho(t))$, so the unique representatives $\beta(\varrho)^{*}$ and $\beta(\rho)^{*}$ must also coincide on $(\tau,\sT)$.
  In particular, by global continuity of the representatives, $\beta(\rho^{*}(\tau)) = \beta(\varrho)^{*}(\tau) = \beta(\rho)^{*}(\tau)$.
  This is the desired property for $\tau \in (0,\sT)$.
  For $\tau = 0$, we repeat the foregoing proof, but this time extend $(0,\sT)$ to $(-\delta,\sT)$ for any $\delta>0$ instead.
  Analogously, for $\tau = \sT$, we extend to $(0,\sT+\delta)$.
  This is a classical technique to prove that renormalized solutions attain the correct initial value, see for example~\cite[Section~2.3]{DeLellis2008}, and works exactly as before with more notation overhead.
  We thus skip the details.
\end{proof}

General trace renormalization also yields a \enquote{trace product} that will be a cornerstone for the proof of the duality formula in \zcref{thm:duality-formula} below.

\begin{theorem}[Trace product] \label{thm:trace-product-rule-time-d} Let $b \in \Le^\infty(\Q; \R^d) \cap \Le^1(0,\sT; \BV(\Omega;\R^d))$ with $\dive(b) \in \Le^\infty(\Q)$.
  Suppose that $\rho,q \in \sol(b)$. Then $\rho q \in\sol(b)$ with\begin{align*}
    \tr (\rho q b) = \rho_\Lambda q_\Lambda \tr(b)~\text{a.e.\ on}~\Lambda, \qquad (\rho q)(t) = \rho(t)q(t)~\text{for every}~t \in [0,\sT].
  \end{align*}
\end{theorem}
\begin{proof}
  We first use the Ambrosio renormalization result to show that $\rho q \in \sol(b)$.
  This will be immediate from polarization.
  Indeed, by \zcref{prop:ambrosio} with $\beta(s) = s^2$, we have $(\rho + q)^2,\rho^2,q^2 \in \sol(b)$.
  It thus follows that $\rho q = \frac{1}{2} ((\rho + q)^2 - \rho^2 - q^2) \in \sol(b)$, too.
  We show the trace identities for the products, starting with the lateral trace.
  For this, we use the trace renormalization formula~\eqref{eq:trace-renormalization} as in \zcref{thm:trace-renormalization}, again with $\beta(s) = s^2$, by comparing first-renormalize-then-expand to first-expand-then-renormalize.
  This is equivalent to a direct polarization formula as before but, we hope, easier to follow for the reader.
By linearity of $\tr$, we have $(\rho + q)_\Lambda = \rho_\Lambda + q_\Lambda$.
  Applying $\beta(s) = s^2$ to $\rho + q$ thus gives, almost everywhere on $\Lambda$,
  \begin{equation*}
    \tr\bigl((\rho+q)^2 b\bigr) = (\rho_\Lambda + q_\Lambda)^2 \tr(b) = \bigl(\rho_\Lambda^2 + 2\rho_\Lambda q_\Lambda + q_\Lambda^2\bigr) \tr(b).
  \end{equation*}
  On the other hand, expanding the square first and applying~\eqref{eq:trace-renormalization} to $\rho$ and $q$ individually yields
  \begin{equation*}
    \tr\bigl((\rho+q)^2 b\bigr) = \tr(\rho^2 b) + 2\tr(\rho q b) + \tr(q^2 b) = \bigl(\rho_\Lambda^2 + q_\Lambda^2\bigr) \tr(b) + 2 \tr(\rho q b).
  \end{equation*}
  Comparing both yields the claim for the lateral trace.
  For the product for every $t \in [0,\sT]$, we use the same trick.
  It will be more transparent to use the continuous representatives here.
  So consider the representatives $\rho^{*},q^{*}$ and $(\rho q)^{*}$ as well as $(\rho + q)^{*}$ in $\C([0,\sT]; \Lews{\Omega})$.
  Let $t \in [0,\sT]$.
  It is clear that $(\rho + q)^{*}(t) = \rho^{*}(t) + q^{*}(t)$.
  We apply the pointwise renormalization as in \zcref{prop:renormalization-in-time} to $\rho + q$ with $\beta(s) = s^2$ to obtain
  \begin{equation*}
    \bigl[(\rho+q)^2\bigr]^{*}(t) = \bigl[(\rho+q)^{*}(t)\bigr]^2 = \bigl[\rho^{*}(t) + q^{*}(t)\bigr]^2 = \rho^{*}(t)^2 + 2 \rho^{*}(t) q^{*}(t) + q^{*}(t)^2.
  \end{equation*}
  On the other hand, with a similar argument,
  \begin{equation*} \bigl[(\rho + q)^2\bigr]^{*}(t) = \bigl[\rho^2 + 2\rho q + q^2\bigr]^{*}(t) = \rho^{*}(t)^{2} + 2 (\rho q)^{*}(t) + q^{*}(t)^2
  \end{equation*}
  and the claim $(\rho q)^{*}(t) = \rho^{*}(t) q^{*}(t)$ follows.
\end{proof}

We further mention that the $\Lews{\Omega}$-continuous representative of the distributional solution $\rho$ provided by \zcref{thm:uniqueness-theorem} is in fact (strongly) continuous into $\Le^p(\Omega)$ for all $1 \leq p < \infty$.
This again relies on the renormalization property of $\rho\in \sol(b)$ which comes from the properties of $b$ as assumed in the last results.
Without these, strong continuity in time may fail, even if $\dive(b) = 0$, see~\cite{Depauw2003} and~\cite[Part~I, Remark~5.2]{AmbrosioEtAl2008}.
With \zcref{prop:renormalization-in-time}, the desired continuity follows quite directly, so we give the short proof.

\begin{proposition}
  \label{prop:continuity-in-time}
  Let $b \in \Le^\infty(\Q; \R^d) \cap \Le^1(0,\sT; \BV(\Omega;\R^d))$ with $\dive(b) \in \Le^\infty(\Q)$.
  Let $\rho \in \sol(b)$ with the $\Lews{\Omega}$-continuous representative $\rho^{*}$.
  Then $\rho^{*} \in \C([0, \sT]; \Le^p(\Omega))$ for all $1 \leq p < \infty$.
\end{proposition}

\begin{proof}
  We use \zcref{prop:renormalization-in-time} with $\beta(s) = s^2$.
  Then $t \mapsto \rho^{*}(t) \in \Lews{\Omega}\subseteq \Le^2_w(\Omega)$ and $t \mapsto \norm{\rho^{*}(t)}_{\Le^2(\Omega)}$ are continuous on $[0,\sT]$.
  It follows that $\rho^{*} \in \C([0,\sT];\Le^2(\Omega))$ which implies the claim for $1 \leq p \leq 2$ since $\abs{\Omega} < \infty$.
  For $2 < p < \infty$, observe that $\norm{\rho^{*}(t)}_{\Le^{\infty}(\Omega)} \leq \norm{\rho}_{\Le^{\infty}(\Q)}$ for \emph{all} $t \in [0,\sT]$ by \zcref{cor:point-evaluation-continuous}.
  Let $t,s \in [0,\sT]$.
  With Hölder's inequality, we find
  \begin{align*}
    \norm{\rho^{*}(t) - \rho^{*}(s)}_{\Le^{p}(\Omega)} & \leq \norm{\rho^{*}(t) - \rho^{*}(s)}_{\Le^{\infty}(\Omega)}^{1-\frac{2}{p}}\norm{\rho^{*}(t) - \rho^{*}(s)}_{\Le^{2}(\Omega)}^{\frac{2}{p}} \\ & \leq 2 \norm{\rho}_{\Le^{\infty}(\Q)}^{1-\frac{2}{p}} \norm{\rho^{*}(t) - \rho^{*}(s)}_{\Le^{2}(\Omega)}^{\frac{2}{p}},
  \end{align*}
  so $t \mapsto \rho^{*}(t)$ is continuous into $\Le^p(\Omega)$.
\end{proof}

It follows that the distributional solutions provided by \zcref{thm:uniqueness-theorem} have a representative that is continuous into $\Lews{\Omega}$ and into all $\Le^p(\Omega)$ for $1 \leq p < \infty$.
We use the following slight abuse of notation.

\begin{corollary}
  \label{cor:distri-solutions-are-cont}
  In the situation of \zcref{thm:uniqueness-theorem}, the unique distributional solution $\rho$ of~\eqref{eq:main-equation} satisfies $\rho \in \C([0, \sT]; \Lews{\Omega}) \cap \C([0, \sT]; \Le^p(\Omega))$ for all $1 \leq p < \infty$.
\end{corollary}

\section{Duality formula}\label{sec:duality-formula}

In the introduction we already motivated the use of a duality formula for first-order optimality conditions to~\eqref{eq:oc-problem}, since it allows us to derive optimality conditions and a gradient representation for the reduced objective function via adjoint calculus, which is the basis of efficient numerical algorithms.
However, the duality formula itself is also of intrinsic value, cf.\ also~\cite[Theorem~II.6]{DL89}.

We begin with a framework for the adjoint equation, which is a backwards-in-time continuity equation of the general form
\begin{equation}\label{eq:backwards-equation}\left.
    \begin{aligned}
      \partial_t q + \dive\bigl(b q\bigr)  & = c q + f && \text{in}~ \Q, \\
      q(\sT) &= \bar q  && \text{in}~ \Omega, \\
      q &= \bar g && \text{on}~\Gp(b)
    \end{aligned}\qquad\right\}\tag{BCE}
\end{equation}
with given data $b,c,f,\bar{q}$ and $\bar{g}$ consisting of bounded functions, similar to before.
Observe that~\eqref{eq:backwards-equation} has its boundary condition on the \emph{outflow} region $\Gp = \Gp(b)$, and its data at the final time~$\sT$.
We define solutions in analogy to \zcref{def:distributional-solution}.

\begin{definition}[Distributional solution to the backward equation]\label{def:distri-solution-backwards}
  Let $b \in \Le^{\infty} (\Q; \R^d)$ with $\dive(b)\in \mathcal{M}(\Q)$.
  Additionally, let $\bar g \in \Le^\infty(\Gp)$, $\bar q \in \Le^\infty(\Omega)$ and $c, f \in \Le^\infty(\Q)$ be given.
  Then we say that $q \in \Le^{\infty}(\Q)$ is a distributional solution to~\eqref{eq:backwards-equation} if $\ddive(qB) = cq + f$ in the sense of distributions on $\Q$ and
  \begin{equation*}
    q_\sT = \bar q~\text{a.e.\ in}~\Omega, \qquad \tr(qb) = \bar g \tr(b)~\text{a.e.\ on}~\Gp.
  \end{equation*}
\end{definition}

Existence and uniqueness follow from the forward theory by reversing time, which turns the outflow region of $b$ into the inflow region of $-b$ and the final value into an initial value:

\begin{theorem}\label{thm:uniqueness-theorem-adjoint}
  Let $b \in \Le^\infty(\Q; \R^d) \cap \Le^1(0,\sT; \BV(\Omega;\R^d))$ with $\dive(b) \in \Le^\infty(\Q)$ and let $\bar g \in \Le^\infty(\Gp)$, $\bar q \in \Le^\infty(\Omega)$ and $c, f \in \Le^\infty(\Q)$ be given.
  Then there exists a unique distributional solution $q$ to~\eqref{eq:backwards-equation}.
  Moreover, $q \in \C([0, \sT]; \Lews{\Omega}) \cap \C([0, \sT]; \Le^p(\Omega))$ for all $1 \leq p < \infty$.
\end{theorem}

\begin{proof}
  Let $\Phi(t,x) \coloneq (\sT - t,x)$, and put $q_\Phi \coloneq q \circ \Phi$ as well as $\tilde b \coloneq - b \circ \Phi$ and $\tilde B \coloneq (1, \tilde b)$.
  The chain rule and the change of variables $\Phi$ give
  \begin{equation*}
    \int_\Q q_\Phi \tilde B \cdot \nabla_{t,x} \varphi \dd x \dd t = - \int_\Q q B \cdot \nabla_{t,x} (\varphi \circ \Phi) \dd x \dd t \qquad (\varphi \in \C_c^\infty(\R \times \R^d)).
  \end{equation*}
  Inserting this into~\eqref{eq:distr_norm_trace}, we find that $\ddive(q_\Phi \tilde B) = -\ddive(qB) \circ \Phi$ and that $\tr(q_\Phi \tilde B; \partial\Q) = -\tr(qB; \partial\Q) \circ \Phi$, where $\Phi$ exchanges $\{0\} \times \Omega$ and $\{\sT\} \times \Omega$.
  So $q \in \sol(b)$ if and only if $q_\Phi \in \sol(\tilde b)$, and $(q_\Phi)_0 = q_\sT$.
  Moreover, a.e.\ on $\Lambda$, we have $\tr(q_\Phi \tilde b) = - \tr(qb) \circ \Phi$ as well as $\tr(\tilde b) = - \tr(b) \circ \Phi$, so $\Gm(\tilde b) = \Phi(\Gp(b))$ up to a null set.
  Hence $q$ is a distributional solution to~\eqref{eq:backwards-equation} \emph{if and only if} $\rho \coloneq q_\Phi$ is a distributional solution to the forward equation
  \begin{equation*}
\begin{aligned}
      \partial_t \rho + \dive\bigl(\tilde b \rho\bigr) & = -(c \circ \Phi) \rho - f \circ \Phi && \text{in}~\Q, \\
      \rho(0) &= \bar q && \text{in}~\Omega, \\
      \rho &= \bar g \circ \Phi && \text{on}~\Gm(\tilde b).
    \end{aligned}\end{equation*}
  Its data satisfy the assumptions of \zcref{thm:uniqueness-theorem,cor:distri-solutions-are-cont}, and both properties carry over from $\rho$ to $q$.
\end{proof}

The duality formula relates the solutions of a forward equation and of an associated backward equation of the above type.

\begin{theorem}[Duality formula]\label{thm:duality-formula}
  Let $b \in \Le^\infty(\Q; \R^d) \cap \Le^1(0,\sT; \BV(\Omega;\R^d))$ with $\dive(b) \in \Le^\infty(\Q)$.
  Furthermore, let functions $c, f_1, f_2 \in \Le^\infty(\Q)$, lateral boundary data $g_1 \in \Le^\infty(\Gm)$ and $g_2 \in \Le^\infty(\Gp)$ and initial and terminal values $\bar \rho, \bar q \in \Le^\infty(\Omega)$ be given.
Let $\rho \in \sol(b)$ be the unique distributional solution of
  \begin{equation}
    \left.\begin{aligned}
      \partial_t \rho + \dive\bigl(b \rho\bigr)  & = c \rho + f_1 && \text{in}~ \Q, \\
      \rho(0) &= \bar \rho  && \text{in}~\Omega, \\
      \rho &= g_1 && \text{on}~\Gm
    \end{aligned} \qquad \right\}\label{eq:duality-formula-forward}
  \end{equation}
  and let $q \in \sol(b)$ be the unique distributional solution of the backward problem
  \begin{equation}
    \label{eq:duality-formula-backward}
    \left.
    \begin{aligned}
      \partial_t q + \dive\bigl(b q\bigr)  & = \dive (b) q - cq + f_2 && \text{in}~ \Q, \\
      q(\sT) &= \bar q  && \text{in}~\Omega, \\
      q &= g_2 && \text{on}~\Gp. \end{aligned}\qquad\right\}
  \end{equation}
  Then
  \begin{multline*}
    \dint  (f_1 q + f_2 \rho) \dd x \dd t= \intom \rho(\sT)\, \bar q \dd x - \intom \bar \rho \, q(0) \dd x \\  + \int_{\Gm} \tr(qb) g_1 \dd \sigma + \int_{\Gp} \tr(\rho b) g_2 \dd \sigma.
  \end{multline*}

\end{theorem}

\begin{proof}
  We first show that for $B = (1, b)$ as before, $\ddive(\rho q B) = f_1 q + f_2 \rho$, which can be seen as \enquote{interior duality}.
  Then we use \zcref{thm:trace-product-rule-time-d} to complete the duality formula as stated.
  For interior duality, we rely on the Ambrosio renormalization theorem.
  As in the proof of \zcref{thm:trace-product-rule-time-d}, we have $\rho q \in \sol(b)$ from polarization.
  Spelling out $\ddive(\rho q B)$ with $\rho q = \frac{1}{2}((\rho + q)^2 - \rho^2 - q^2)$ using~\eqref{eq:ambrosio-Div} yields
  \begin{equation}
    \label{eq:Div-for-product}
    \begin{split}
      \ddive(\rho q B) & = \ddive(\rho B)q + \ddive (q B)\rho - \rho q \dive(b) \\
      & = c\rho q + f_1q + \rho q \dive(b) - c\rho q + f_2\rho - \rho q \dive(b) = f_1q + f_2\rho.
    \end{split}
  \end{equation}
Now we incorporate the boundary terms.
We are in a position to use \zcref{thm:trace-product-rule-time-d} for $\rho q$.
 First we obtain, almost everywhere on $\Lambda = (0,\sT) \times \partial\Omega$,
  \begin{equation*}
    \tr (\rho q b) = \rho_\Lambda q_\Lambda \tr(b).
  \end{equation*}
  With $\rho$ and $q$ being the distributional solutions to~\eqref{eq:duality-formula-forward} and~\eqref{eq:duality-formula-backward}, we have $\rho_\Lambda = g_1$ and $q_\Lambda = g_2$, almost everywhere on $\Gm$ and $\Gp$, respectively, by \zcref{def:distributional-solution,def:distri-solution-backwards}.
  Since $\tr(b) = 0$ on $\Lambda \setminus (\Gm \cup \Gp)$, and with \zcref{rem:trace-b-zero-implies-trace-brho}, it follows that, almost everywhere on $\Lambda$,
  \begin{equation*}
     \tr (\rho q b) = g_1 \tr(qb) \mathds{1}_{\Gm} + g_2 \tr(\rho b) \mathds{1}_{\Gp}.
  \end{equation*}
  Further, by \zcref{lem:weak-continuity-and-trace,thm:trace-product-rule-time-d} again,
  \begin{align*}
    -\tr(\rho qB; \partial\Q) \restrict (\{0\}\times \Omega) = (\rho q)(0) =
\rho(0) q(0) = \bar \rho q(0).
  \end{align*}
By the same argument,
  \begin{align*}
    \tr(\rho qB; \partial\Q) \restrict (\{\sT\}\times \Omega) =  \rho(\sT) q(\sT) =  \rho(\sT) \bar q.
  \end{align*}
  So overall we find, for all $\varphi \in \C_c^{\infty}(\R\times\R^d)$,
  \begin{multline*}
    \bigl\langle\tr(\rho q B; \bQ),\varphi\bigr\rangle = \int_{\Gm} g_1 \tr(qb)\,\varphi \dd \sigma + \int_{\Gp} g_2 \tr(\rho b)\, \varphi\dd \sigma \\  + \int_{\Omega} \rho(\sT) \bar q\, \varphi(\sT,\cdot) \dd x - \int_{\Omega} \bar \rho q(0)\, \varphi(0,\cdot) \dd x.
  \end{multline*}
  Thus, with the distributional normal trace~\eqref{eq:distr_norm_trace} for $\rho q B$ with $\ddive(\rho qB) = f_1q + f_2\rho$,
  \begin{multline*}
    \int_{\Q} (f_1q + f_2\rho)\varphi \dd x \dd t + \int_{\Q} \rho q B \cdot \nabla_{t,x}\varphi \dd x \dd t = \int_{\Gm} g_1 \tr(qb)\,\varphi \dd \sigma \\+ \int_{\Gp} g_2 \tr(\rho b)\, \varphi\dd \sigma   + \int_{\Omega} \rho(\sT) \bar q\, \varphi(\sT,\cdot) \dd x - \int_{\Omega} \bar \rho q(0)\, \varphi(0,\cdot) \dd x.
  \end{multline*}
  Now pick a $\varphi \in \C_{c}^{\infty}(\R\times\R^d)$ such that $\varphi \equiv 1$ on a neighborhood of $\overline{\Q}$ to obtain the duality formula.
\end{proof}

\section{Extension to square-integrable data}\label{sec:l2}

The renormalization properties from \zcref{sec:trace-renorm} allow us to derive energy-type \emph{a priori} estimates rigorously for distributional solutions, without any formal smoothness assumptions.
Applied with $\beta(s) = s^2$, these control the solution and the lateral boundary values in $\Le^2$-type norms.
By density, we can then extend the foregoing analysis to square-integrable data and obtain a well-defined notion of solution.
Let us point out that we do \emph{not} claim that these extended solutions are the only solutions in the distributional sense for the given data, see \zcref{rem:extended-solution-uniqueness}.

To make this precise, throughout this section we assume the regularity setting of \zcref{thm:uniqueness-theorem}, under which the renormalization properties of \zcref{sec:trace-renorm} hold, that is, $b \in \Le^\infty(\Q; \R^d) \cap \Le^1(0,\sT; \BV(\Omega;\R^d))$ with $\dive(b) \in \Le^\infty(\Q)$, and $c \in \Le^\infty(\Q)$.

It will be useful to write $\Le^p_b(\Gamma) \coloneq \Le^p(\Gamma; \abs{\tr(b)} \dd \sigma)$ for a measurable set $\Gamma \subseteq \Lambda$ and $1 \leq p \leq \infty$.
Further, for $t \in (0,\sT]$, we put $\Q_t \coloneq (0,t) \times \Omega$ and $\Lambda_t \coloneq (0,t) \times \partial\Omega$, as well as $\Gamma^\pm_t \coloneq \Gamma^\pm \cap \Lambda_t$.

\begin{lemma}[Energy identity]\label{lem:energy-identity}
  In the situation of \zcref{thm:uniqueness-theorem}, let $\rho$ be the distributional solution to~\eqref{eq:main-equation}.
  Then, for all $\tau \in (0,\sT]$,
  \begin{multline*}
    \norm{\rho(\tau)}_{\Le^2(\Omega)}^2 + \int_{\Gamma^+_\tau} \rho_\Lambda^2 \, \abs{\tr(b)} \dd \sigma \\
    = \norm{\bar \rho}_{\Le^2(\Omega)}^2 + \int_{\Gamma^-_\tau} u^2 \, \abs{\tr(b)} \dd \sigma + \int_{\Q_\tau} \bigl( (2c - \dive(b)) \rho^2 + 2 f \rho \bigr) \dd x \dd t.
  \end{multline*}
  In particular,
    \begin{multline*}
    \sup_{t \in [0,\sT]} \norm{\rho(t)}_{\Le^2(\Omega)} + \norm{\rho_\Lambda}_{\Le^2_b(\Gp)} \\ \leq  2\bigl( \norm{\bar \rho}_{\Le^2(\Omega)} + \norm{u}_{\Le^2_b(\Gm)} + \norm{f}_{\Le^2(\Q)} \bigr) \exp\Bigl(\frac12 \int_0^{\sT} \bigl(\norm{(2c-\dive(b))_+}_{\Le^{\infty}(\Omega)} +1\bigr) \dd t\Bigr).
  \end{multline*}
\end{lemma}

\begin{proof}
  We renormalize again with $\beta(s) = s^2$.
  \zcref{prop:ambrosio} shows that $\rho^2 \in \sol(b)$ with $\ddive(\rho^2 B) = (2c - \dive b) \rho^2 + 2 f \rho$.
  Now let $\tau \in (0,\sT]$.
  Then, with \zcref{lem:weak-continuity-and-trace,prop:renormalization-in-time} in mind, taking the distributional normal trace~\eqref{eq:distr_norm_trace} for $\rho^2$ on $\Q_\tau$ for a test function $\varphi \in \C_c^{\infty}(\R \times \R^d)$ with $\varphi \equiv 1$ on a neighborhood of $\Q_\tau$ gives
  \begin{equation*}
    \int_{\Omega} \rho^2(\tau)  \dd x + \int_{\Lambda_\tau} \tr(\rho^2 b)  \dd \sigma = \int_{\Omega} \bar{\rho}^2\dd x + \int_{\Q_\tau} \ddive(\rho^2 B) \dd x \dd t.
  \end{equation*}
  With lateral trace renormalization as in \zcref{thm:trace-renormalization} and $\tr(\rho b) = u \tr(b)$ on $\Gm_\tau$, we have
  \begin{equation*}
    \int_{\Lambda_\tau} \tr(\rho^2 b)  \dd \sigma = \int_{\Gp_\tau} \rho_{\Lambda}^2 \, \abs{\tr(b)} \dd \sigma - \int_{\Gm_\tau} u^2 \, \abs{\tr(b)} \dd \sigma
  \end{equation*}
  and the energy identity follows.
  Here we have used that $\rho_{\Lambda_{\tau}} = \rho_{\Lambda} \restrict \Lambda_\tau$, which is easily seen from the definition.
  Now a routine application of Gronwall's inequality shows that
  \begin{multline*}
    \int_{\Omega} \rho^2(\tau)  \dd x + \int_{\Gp_\tau} \rho_{\Lambda}^2 \, \abs{\tr(b)} \dd \sigma  \\  \leq \bigl( \norm{\bar \rho}_{\Le^2(\Omega)}^2 + \norm{u}_{\Le^2_b(\Gm_{\tau})}^2 + \norm{f}_{\Le^2(\Q_{\tau})}^2 \bigr) \exp\Bigl(\int_0^{\tau}\bigl(\norm[\big]{(2c - \dive(b))_{+}}_{\Le^{\infty}(\Omega)}+1\bigr)\dd t\Bigr).
  \end{multline*}
  Call the left-hand side $E(\tau)$ and the exponential factor $M(\tau)$.
  Then some easy estimates show that
  \begin{equation*}
   \max_{\tau \in [0,\sT]} E(\tau)^{\frac{1}{2}} \leq \bigl( \norm{\bar \rho}_{\Le^2(\Omega)} + \norm{u}_{\Le^2_b(\Gm)} + \norm{f}_{\Le^2(\Q)} \bigr) M(\sT)^{\frac12}
 \end{equation*}
 and the claim follows.
\end{proof}

\begin{remark}\label{rem:energy-lp}
  A similar argument with $\beta(s) = \abs{s}^p$ for $p \in (1,\infty)$ yields the analogue of \zcref{lem:energy-identity} in $\Le^p(\Omega)$ and $\Le^p_b(\Gamma^\pm)$, and by taking appropriate limits, also the extremal cases $p=1$ and $p=\infty$ could be treated.
  We also mention that one could argue in a more complicated manner to obtain an estimate with $f$ in the $\Le^1(0,\sT; \Le^2(\Omega))$ norm.
  However, we content ourselves with the above version that is sufficient for our needs.
\end{remark}

\begin{remark}\label{rem:energy-backward}
  By time reversal as in the proof of \zcref{thm:uniqueness-theorem-adjoint}, the distributional solution $q$ to~\eqref{eq:backwards-equation} satisfies
  \begin{multline*}
    \sup_{t \in [0,\sT]} \norm{q(t)}_{\Le^2(\Omega)} + \norm{q_\Lambda}_{\Le^2_b(\Gm)} \\ \leq 2\bigl( \norm{\bar q}_{\Le^2(\Omega)} + \norm{\bar g}_{\Le^2_b(\Gp)} + \norm{f}_{\Le^2(\Q)} \bigr) \exp\Bigl(\frac12 \int_0^{\sT} \bigl(\norm{(\dive(b) - 2c)_+}_{\Le^{\infty}(\Omega)} +1\bigr) \dd t\Bigr).
  \end{multline*}
  Here $q_\Lambda$ on $\Gm$ is the free boundary value of $q$, since $\Gm$ is the outflow region in reversed time.
\end{remark}

We further note that \zcref{lem:a-priori-estimates,rem:trace-b-zero-implies-trace-brho} show that the linear operator
\begin{equation*}
  S \colon \Le^\infty(\Omega) \times \Le^\infty_b(\Gm) \times \Le^\infty(\Q) \to \sol(b) \times \Le^\infty_b(\Gp), \qquad (\bar \rho, u, f) \mapsto (\rho,\rho_{\Lambda})
\end{equation*}
is in fact continuous. With \zcref{lem:energy-identity}, we can extend this operator to $\Le^2$ data:

\begin{theorem}[Extended solutions]\label{thm:l2-extension}
  The operator $S$ has a unique extension to a continuous linear operator
  \begin{equation*}
    S_2 \colon \Le^2(\Omega) \times \Le^2_b(\Gm) \times \Le^2(\Q) \to \C([0,\sT];\Le^2(\Omega)) \times \Le^2_b(\Gp).
  \end{equation*}
\end{theorem}

\begin{proof}
  This is immediate from the estimate in \zcref{lem:energy-identity} and density of $\Le^\infty(\Omega) \times \Le^\infty_b(\Gm) \times \Le^\infty(\Q)$ in $\Le^2(\Omega) \times \Le^2_b(\Gm) \times \Le^2(\Q)$.
\end{proof}

\begin{definition}\label{def:extended-solution}
  For $(\rho, \theta) = S_2(\bar \rho, u, f)$ as in \zcref{thm:l2-extension}, we call $\rho$ the \emph{extended solution} to~\eqref{eq:main-equation} with data $(\bar \rho, u, f) \in\Le^2(\Omega) \times \Le^2_b(\Gm) \times \Le^2(\Q)$, and put $\rho_\Lambda \coloneq \theta$ on $\Gp$.
\end{definition}

\begin{lemma}
  \label{lem:extended-solutions-properties}
  For $(\bar \rho, u, f) \in\Le^2(\Omega) \times \Le^2_b(\Gm) \times \Le^2(\Q)$, the extended solution $\rho$ and $\rho_{\Lambda}$ on $\Gp$ satisfy the estimate in \zcref{lem:energy-identity}.
  Moreover, for every $\varphi \in \C^{\infty}_c (\R \times \R^d)$,
  \begin{multline}\label{eq:l2-weak-formulation}
    \int_{\Gm} u \tr(b) \varphi \dd\sigma + \int_{\Gp} \rho_{\Lambda} \tr(b) \varphi \dd \sigma + \int_{\Omega}\varphi(\sT,\cdot)\rho(\sT) \dd x - \int_\Omega \varphi(0,\cdot) \bar \rho \dd x \\
    = \dint \rho \bigl( \partial_t \varphi + b \cdot \nabla \varphi \bigr) \dd x \dd t + \dint (c \rho + f) \varphi \dd x \dd t.
  \end{multline}
\end{lemma}

\begin{proof}
  The estimate in \zcref{lem:energy-identity} is satisfied for the extended solution by construction.
  The variational identity~\eqref{eq:l2-weak-formulation} holds true for distributional solutions $\rho \in \sol(b)$ with bounded data per \zcref{rem:actual-distr-formulation} and $\tr(\rho b) = \rho_{\Lambda} \abs{\tr(b)}$ on $\Lambda \setminus \Gm$, cf.\ \zcref{rem:trace-b-zero-implies-trace-brho}.
  Every term is linear and continuous in either data $(\bar \rho, u, f)\in\Le^2(\Omega) \times \Le^2_b(\Gm) \times \Le^2(\Q)$ or associated solution $(\rho,\rho_{\Lambda}) \in \C([0,\sT]; \Le^2(\Omega)) \times \Le^2_b(\Gp)$.
  The identity for fixed $\varphi\in \C_c^{\infty}(\R \times \R^d)$ is thus preserved when approximating $(\bar \rho, u, f)\in\Le^2(\Omega) \times \Le^2_b(\Gm) \times \Le^2(\Q)$ with bounded data and passing to the limit using \zcref{thm:l2-extension}.
\end{proof}

\begin{remark}\label{rem:extended-solution-uniqueness}
  Extended solutions satisfy~\eqref{eq:l2-weak-formulation}, so we could say that they are distributional solutions to~\eqref{eq:main-equation} with $\Le^2$ data.
  We do not consider the interesting question whether they are the \emph{only} functions in $\C([0,\sT];\Le^2(\Omega))$ that satisfy~\eqref{eq:l2-weak-formulation} or whether they are the unique distributional solution to~\eqref{eq:main-equation} with $\Le^2$ data, nor do we claim that this is the case.
  In fact, for the present case of $\BV$ drift fields, the renormalization result in \zcref{prop:ambrosio} that seems like a natural candidate to obtain such a uniqueness result relies on the boundedness of $\rho$.
  We mention that uniqueness of unbounded distributional solutions is a delicate question in general, see for instance the non-uniqueness results in~\cite{ModenaSzekelyhidi2018,ModenaSattig2020,BrueColomboDeLellis2021} for related settings.
  On the other hand, for the transport equation with Sobolev drift fields in $\Le^1(0,\sT;\W^{1,p'}(\Omega;\R^d))$ with bounded divergence on smooth domains, uniqueness of weak solutions in $\Le^\infty(0,\sT;\Le^p(\Omega))$ for $\Le^p$-type initial and boundary data is shown in~\cite{EtoGiga2025}, where $1 \leq p < \infty$.
  Drift fields of bounded variation would formally correspond to $p' = 1$ there, which suggests that bounded solutions are the natural class for an extension of this technique to the $\BV$ case.
  For the optimal control problem, the extended solutions obtained as limits of unique distributional solutions for bounded data from the extension procedure are sufficient for our needs, see also \zcref{prop:bounded-approximation}.
\end{remark}

The same results hold equally well for the backward equation~\eqref{eq:backwards-equation} by time reversal.

\begin{corollary}\label{cor:l2-extension-backward}
  The analogues of \zcref{thm:l2-extension,lem:extended-solutions-properties} hold for~\eqref{eq:backwards-equation} with data $(\bar q, \bar g, f) \in \Le^2(\Omega) \times \Le^2_b(\Gp) \times \Le^2(\Q)$, with the free boundary value $q_\Lambda \in \Le^2_b(\Gm)$ and the estimate in \zcref{rem:energy-backward}.
\end{corollary}

\begin{corollary}[Duality formula for extended solutions]\label{cor:l2-duality}
  Let $f_1, f_2 \in \Le^2(\Q)$, $g_1 \in \Le^2_b(\Gm)$, $g_2 \in \Le^2_b(\Gp)$ and $\bar \rho, \bar q \in \Le^2(\Omega)$.
  Let $\rho$ and $q$ be the extended solutions of~\eqref{eq:duality-formula-forward} and~\eqref{eq:duality-formula-backward}, respectively.
  Then
  \begin{multline*}
    \dint (f_1 q + f_2 \rho) \dd x \dd t = \intom \rho(\sT)\, \bar q \dd x - \intom \bar \rho \, q(0) \dd x \\
    - \int_{\Gm} g_1 q_\Lambda \, \abs{\tr(b)} \dd \sigma + \int_{\Gp} g_2 \rho_\Lambda \, \abs{\tr(b)} \dd \sigma.
  \end{multline*}
\end{corollary}

\begin{proof}
  We argue by approximation by bounded data as in the proof of \zcref{lem:extended-solutions-properties}.
  For such bounded data, the duality formula as in \zcref{thm:duality-formula} holds true with the distributional solutions $\rho$ and $q$ of~\eqref{eq:duality-formula-forward} and~\eqref{eq:duality-formula-backward}.
  Rewrite $\tr(qb) = q_{\Lambda}\tr(b) = - q_{\Lambda} \abs{\tr(b)}$ on $\Gm$ and $\tr(\rho b) = \rho_{\Lambda} \abs{\tr(b)}$ on $\Gp$.
  Approximate the given $\Le^2$ data with bounded ones by density.
  The associated distributional solutions and their lateral boundary values on $\Gp$ and $\Gm$, respectively, converge to extended solutions $\rho,q$ in $\C([0,\sT];\Le^2(\Omega))$ and to $\rho_{\Lambda}$ and $q_{\Lambda}$ in $\Le^2_b(\Gp)$ and $\Le^2_b(\Gm)$ by \zcref{thm:l2-extension,cor:l2-extension-backward}, and this is enough to pass to the limit and preserve the duality formula.
\end{proof}

\section{Optimal control}\label{sec:existence-of-oc}

The theory developed above allows a complete treatment of the optimal control problem~\eqref{eq:oc-problem} with square-integrable data and controls.
Since \zcref{thm:l2-extension} provides a well-defined solution operator for such data,~\eqref{eq:oc-problem} becomes a linear-quadratic optimal control problem in the Hilbert space $\Le^2_b(\Gm)$, and existence, uniqueness and first-order optimality conditions follow by standard arguments once the adjoint is identified by the duality formula in \zcref{cor:l2-duality}.
A direct treatment of the optimal control problem in the $\Le^\infty$ setting as developed before \zcref{sec:l2} is possible as well, but more involved, since it relies on weak-$\ast$ compactness and a passage to the limit in the state equation by hand.
We therefore use the extension from \zcref{sec:l2}, which is based on the renormalization property.

Throughout this section, in addition to the standing assumptions of \zcref{sec:l2} on $b$ and $c$, the remaining data in~\eqref{eq:oc-problem} satisfy the following:
\begin{itemize}
\item $\rhoini \in \Le^2(\Omega)$ and $f \in \Le^2(\Q)$,
\item $\rho_d \in \Le^2(\Q)$ and $\rho_{d, \sT}\in \Le^2(\Omega)$, also $\gamma, \gamma_\sT \geq 0$ with $\gamma + \gamma_{\sT}>0$, and $\lambda>0$,
\item $u_a, u_b \colon \Gm \to [-\infty,\infty]$ are measurable and there exists a $u \in \Le^2_b(\Gm)$ such that $u_a \leq u \leq u_b$ almost everywhere on $\Gm$.
\end{itemize}

\begin{definition}[Control-to-state operator]
  For $u \in \Le^2_b(\Gm)$, let $\rho_u$ be the extended solution to~\eqref{eq:main-equation} with data $(\rhoini, u, f)$ as in \zcref{def:extended-solution}.
  This induces the \emph{control-to-state operator} $F \colon \Le^2_b(\Gm) \to \C([0,\sT];\Le^2(\Omega))$, mapping $u \mapsto \rho_u$.
\end{definition}
By \zcref{thm:l2-extension}, $F$ is affine linear and continuous. More precisely, $F(u) = F_0 + Gu$, where $F_0$ and $Gu$ are the first components of $S_2(\rhoini,0,f)$ and $S_2(0,u,0)$, respectively, and $G \colon \Le^2_b(\Gm) \to \C([0,\sT];\Le^2(\Omega))$ is linear and continuous.

The objective function in~\eqref{eq:oc-problem} is given by $J \colon \C([0,\sT];\Le^2(\Omega)) \times \Le^2_b(\Gm) \to \R$, with
\begin{equation*}
  J(\rho, u) \coloneq\frac{\gamma}{2} \int_0^\sT\int_{\Omega} \abs{\rho - \rho_d}^2 \dd x \dd t  + \frac{\gamma_\sT}2\intom \abs{\rho(\sT) - \rho_{d, \sT}}^2 \dd x + \frac{\lambda}{2} \int _{\Gm} \abs{u}^2 \, \abs{\tr(b)} \dd \sigma.
\end{equation*}
We thus understand~\eqref{eq:oc-problem} as the \emph{reduced optimal control problem}
\begin{equation}
  \min _{u \in \uad} j(u) \coloneq J(F(u), u).\label{eq:reduced-oc-problem}\tag{P}
\end{equation}
Here we define, as customary, the set of admissible controls to be
\begin{equation*}
  \uad \coloneq \Bigl \{ u \in \Le^2_b(\Gm) \colon  u_a \leq u \leq u_b ~\text{a.e.\ on}~ \Gm\Bigr \}.
\end{equation*}
Note that $\uad$ is a closed and convex subset of $\Le^2_b(\Gm)$ that is nonempty by assumption.
We point out that $u_a \equiv -\infty$ and $u_b \equiv \infty$ are allowed, so~\eqref{eq:reduced-oc-problem} also covers the problem without control constraints.

\begin{theorem}\label{thm:existence-boundary-control}
  There exists a unique optimal solution to~\eqref{eq:reduced-oc-problem}.
\end{theorem}

\begin{proof}
  The control-to-state operator $F$ is affine linear and continuous by \zcref{thm:l2-extension}, so $j$ is a continuous quadratic functional on the Hilbert space $\Le^2_b(\Gm)$ that is minimized over a nonempty and weakly closed subset. Since $\lambda>0$ is assumed, $j$ is further coercive and strictly convex. Existence and uniqueness of the minimizer thus follow by standard arguments.
\end{proof}

Next we characterize the optimal solution to~\eqref{eq:reduced-oc-problem} using the adjoint calculus and the duality formula in \zcref{cor:l2-duality}.

\begin{lemma}
  \label{lem:control-to-state-derivative}
  The reduced objective function $j$ in~\eqref{eq:reduced-oc-problem} is smooth on $\Le^2_b(\Gm)$.
  Its derivative at $u \in \Le^2_b(\Gm)$ is given by
  \begin{equation*}
    j'(u)h =  \int_{\Gm} \bigl(\lambda u - q_\Lambda\bigr) h \, \abs{\tr(b)} \dd \sigma \qquad (h \in \Le^2_b(\Gm)),
  \end{equation*}
  where $q \in \C([0,\sT];\Le^2(\Omega))$ is the extended solution to the adjoint equation
  \begin{equation}\left.
  \begin{aligned}
    \partial_t q + \dive\bigl(b q\bigr)  & = \dive(b)q - cq +  \gamma(\rhou - \rho_d)\qquad && \text{in}~ \Q, \\
    q(\sT) &= - \gamma_\sT (\rhou(\sT) - \rho_{d, \sT})  && \text{in}~\Omega, \\
    q &= 0 && \text{on}~\Gp,
  \end{aligned} \quad \right\}\label{eq:adjoint-equation}
\end{equation}
in the sense of \zcref{cor:l2-extension-backward}, and $q_\Lambda \in \Le^2_b(\Gm)$ is its free boundary value.
\end{lemma}
\begin{proof}
  The given data of~\eqref{eq:adjoint-equation} are $\gamma(\rho_u-\rho_d) \in \Le^2(\Q)$ and $- \gamma_\sT (\rhou(\sT) - \rho_{d, \sT}) \in \Le^2(\Omega)$.
  The zero-order coefficient $\dive(b) - c$ is bounded by assumption.
  Accordingly, there is a unique extended solution $q \in \C([0,\sT];\Le^2(\Omega))$ with free boundary value $q_{\Lambda} \in \Le^2_b(\Gm)$ by \zcref{cor:l2-extension-backward}.
  Moreover, the control-to-state operator $F$ is affine linear and continuous.
  In particular, $j$ is smooth.
  Writing $F(u) = F_0 + Gu$, we see that for $h \in \Le^2_b(\Gm)$, the derivative $z = F'(u)h = Gh \in \C([0,\sT];\Le^2(\Omega))$ is the extended solution of
  \begin{equation*}
    \begin{aligned}
      \partial_t z + \dive\bigl(b z\bigr)  & = cz \qquad && \text{in}~ \Q, \\
      z(0) &= 0  && \text{in}~\Omega, \\
      z &= h && \text{on}~\Gm.
    \end{aligned}
  \end{equation*}
  We have
  \begin{equation*}
    j'(u)h  = \gamma \dint(\rhou - \rho_d) z \dd x \dd t  + \gamma_\sT \intom (\rhou(\sT) - \rho_{d, \sT}) z(\sT) \dd x + \lambda \int_{\Gm} u h \, \abs{\tr(b)} \dd\sigma.
  \end{equation*}
  By design, the duality formula in \zcref{cor:l2-duality} applied to $z$ and $q$ finally shows that
  \begin{equation*}
    \gamma \dint(\rhou - \rho_d) z \dd x \dd t  + \gamma_\sT \intom (\rhou(\sT) - \rho_{d, \sT}) z(\sT) \dd x = - \int_{\Gm} q_\Lambda h \, \abs{\tr(b)} \dd \sigma,
  \end{equation*}
  and the claim follows.
\end{proof}

The result of \zcref{lem:control-to-state-derivative} means that $\nabla j(u) = \lambda u - q_\Lambda \in \Le^2_b(\Gm)$ with $q$ as in~\eqref{eq:adjoint-equation}.
Since~\eqref{eq:reduced-oc-problem} is linear-quadratic with $\lambda>0$ and $\abs{\tr(b)} > 0$ almost everywhere on $\Gm$, standard arguments give the following first-order optimality condition, which is both necessary and sufficient.

\begin{theorem}[First-order optimality characterization]\label{thm:first-order}
  An element $\uopt \in \uad$ is the unique minimizer of~\eqref{eq:reduced-oc-problem} if and only if
  \begin{align*}
    \uopt(t,x) = \proj_{[u_a(t,x), u_b(t,x)]}\left( \frac{1}{\lambda} q^{\star}_\Lambda(t,x) \right) \qquad (\text{a.a.}~(t,x) \in \Gm),
  \end{align*}
  where $q^{\star}$ is the adjoint state given by~\eqref{eq:adjoint-equation} for $u = \uopt$ and $q^{\star}_{\Lambda} \in \Le^2_b(\Gm)$ its free boundary value.
\end{theorem}

The construction of the solution operator $S_2$ and the control-to-state operator $F$ by extension of $S$ implies that~\eqref{eq:reduced-oc-problem} is in fact the closure of the associated problem restricted to bounded controls, that is, on $\uad^{\infty} \coloneq\uad \cap \Le^\infty(\Gm)$. Since the transport equation is not smoothing, we cannot expect better regularity of the optimizer $\uopt$ in general.

\begin{proposition}[Approximation by bounded controls]\label{prop:bounded-approximation}
  Suppose that $\uad^{\infty}$ is nonempty.
  Then
  \begin{equation*}
    \min_{u \in \uad} j(u) = \inf_{u \in \uad^{\infty}} j(u).
  \end{equation*}
  Moreover, the optimal solution $\uopt$ to~\eqref{eq:reduced-oc-problem} satisfies
  \begin{equation*}
    \norm{u - \uopt}_{\Le^2_b(\Gm)}^2 \leq \frac{2}{\lambda} \bigl( j(u) - j(\uopt) \bigr) \qquad (u \in \uad).
  \end{equation*}
  In particular, every infimal sequence $(u_k) \subseteq \uad$ for $j$ converges to $\uopt$ in $\Le^2_b(\Gm)$, and such sequences can be chosen in $\uad^\infty$.
\end{proposition}

\begin{proof}
  Let $v \in \uad^{\infty}$ and let $\uopt\in \uad$ be the unique optimal solution to~\eqref{eq:reduced-oc-problem}.
  For $\ell \in \N$, put $u_\ell \coloneq \uopt \mathds{1}_{[\abs{\uopt} \leq \ell]} + v \mathds{1}_{[\abs{\uopt} > \ell]}$.
  Then $u_\ell \in \uad^{\infty}$, and $u_\ell \to \uopt$ in $\Le^2_b(\Gm)$ by dominated convergence.
  As $j$ is continuous, $j(u_\ell) \to j(\uopt)$, and the first claim follows.
  For the estimate, recall that $F(u) = F_0 + Gu$ with $G$ linear.
  Since $j$ is quadratic, its second-order Taylor expansion around $\uopt$ is exact: for every $u \in \Le^2_b(\Gm)$, we have
  \begin{multline*}
    j(u) = j(\uopt) + j'(\uopt)(u - \uopt) + \frac{\gamma}{2} \norm{G(u - \uopt)}_{\Le^2(\Q)}^2 \\
    + \frac{\gamma_\sT}{2} \norm{\bigl(G(u - \uopt)\bigr)(\sT)}_{\Le^2(\Omega)}^2 + \frac{\lambda}{2} \norm{u - \uopt}_{\Le^2_b(\Gm)}^2.
  \end{multline*}
  Since $\uopt$ is the minimizer of $j$ over the convex set $\uad$, we have $j'(\uopt)(u - \uopt) \geq 0$ for all $u \in \uad$, cf.\ \zcref{thm:first-order}.
  Drop the nonnegative terms to obtain the estimate.
  The last claim follows from both foregoing ones.
\end{proof}

\begin{remark}\label{rem:bounded-data-oc}
  If $u_a, u_b \in \Le^\infty(\Gm)$, then $\uopt \in \Le^\infty(\Gm)$, and $\uopt$ is also the unique minimizer of~\eqref{eq:reduced-oc-problem} over bounded controls.
  If moreover $\rhoini$, $f$, $\rho_d$ and $\rho_{d,\sT}$ are bounded, then the optimal state $F(\uopt)$ and the adjoint state $q^\star$ are the distributional solutions in $\sol(b)$.
\end{remark}

\section{Concluding remarks}\label{sec:conclusion}

We expect that some of our assumptions can be weakened.
For example, one of the key tools of this paper, the duality formula in \zcref{thm:duality-formula}, rests only on interior and trace renormalization with $\beta(s) = s^2$, together with a polarization-type argument.
It therefore carries over to every setting in which these renormalization properties are available, for instance to the framework of~\cite{Crippa2024}, where $b$ is of bounded variation only up to parts of the boundary.
Moreover, the assumptions $\dive(b),c \in \Le^\infty(\Q)$ enter through the zero-order terms of the forward and the adjoint equation, cf.~\eqref{eq:adjoint-equation}.
Since uniqueness of solutions in~\cite[Theorem~1.6]{Crippa2024} only requires $\dive(b), c \in \Le^1(0,\sT;\Le^\infty(\Omega))$, we expect our results to extend to this setting, with $\sol(b)$ adapted accordingly.

Within the present setting, the generality of the duality formula makes the adjoint calculus available for a broader class of control problems.
Arguing as in the proof of \zcref{lem:control-to-state-derivative}, the tracking part of $j$ has the gradients $-q(0)$ and $-q$ with respect to the initial value $\bar \rho$ and the source $f$, so these can serve as controls as well.

The optimal control problem at hand could be extended with further aspects such as pointwise bounds on the state $\rho$ or sparse controls, or most notably the control acting through the drift $b$.
The latter in particular is known to be quite delicate since the resulting sensitivity equation mirroring the one for $z$ in the proof of \zcref{lem:control-to-state-derivative} has a distributional right-hand side.
Also, one would have to incorporate the assumed bounds on the divergence of $b$ in a control framework.
We plan to work on related problems in the future.

\textbf{Acknowledgements: } The first author C.L.\ is supported by Evangelisches Studienwerk~e.~V.\ Villigst with a PhD scholarship.
Furthermore, he would like to thank Matteo Nesi for some helpful discussions on the proof of the duality formula. The second author H.M.\  acknowledges funding by the Deutsche Forschungsgemeinschaft (DFG, German Research Foundation) – Project number~551486487.

\textbf{AI statement: } The authors assume responsibility for all content.
An earlier complete version of this work included a lengthy proof of the trace product rule on $\Lambda$ as in \zcref{thm:trace-product-rule-time-d} that mirrored the steps of the proof of the trace renormalization formula as in~\cite[Proposition~4.4]{Crippa2024}.
The idea of using trace renormalization with a polarization-type argument instead was suggested by Claude~Opus~5.5.
This has allowed us to streamline the presentation significantly.

\printbibliography 

\end{document}